\documentclass[a4paper,reqno]{amsart}
\usepackage{amsfonts,amssymb}
\usepackage{tikz-cd,microtype}

\pdfoutput=1 % for arxiv

\theoremstyle{plain}
\newtheorem{theorem}[subsection]{Theorem}
\newtheorem{proposition}[subsection]{Proposition}
\newtheorem{lemma}[subsection]{Lemma}
\newtheorem{corollary}[subsection]{Corollary}

\newtheorem*{theorem*}{Theorem}

\theoremstyle{definition}
\newtheorem{definition}[subsection]{Definition}

\numberwithin{equation}{section}

\begin{document}

\title{Equivariant extensions and Kasparov theory}

\author{Suvrajit Bhattacharjee}

\author{Marzieh Forough} 

\begin{abstract}
Let $G$ be a second countable locally compact group, let $\mathcal{H}$ be the standard unitary representation of $G$, i.e., the countable direct sum of the left regular representation of $G$, and let $\mathcal{K}(\mathcal{H})$ be the $G$-$C^{*}$-algebra of compact operators on $\mathcal{H}$ equipped with the adjoint action of $G$. We provide an alternative proof of the following result due to Kasparov and Thomsen: 
\[
KK_{G}^{1}(A,B) \cong Ext_{G}\left(A \otimes \mathcal{K}(\mathcal{H}),B\right)^{-1},
\]for separable trivially graded $G$-$C^{*}$-algebras $A$ and $B$, where $A \otimes \mathcal{K}(\mathcal{H})$ is equipped with the diagonal $G$-action. We also provide a slight generalization proving that the same result holds without stabilization if one of the $G$-$C^{*}$-algebras $A$ and $B$ is assumed to be proper in a suitable sense.
\end{abstract}

\maketitle

\section{Introduction}
The starting point of this article is the following fundamental result of Kasparov:

\begin{theorem}[{\cite[th.~1, p.~562]{kasparov:operator-k}}]
Let $G$ be a second countable compact group, and let $A$ and $B$ be two separable trivially graded $G$-$C^{*}$-algebras. If $A$ is nuclear then
\[
KK_{G}^{1}(A,B) \cong Ext_{G}(A,B).
\]
\end{theorem}

Recall that for a second countable locally compact group $G$, a short exact sequence 
\begin{equation}
0 \rightarrow B \rightarrow E \rightarrow A \rightarrow 0 \tag{$\eta$}\label{eq:eta}
\end{equation}of $G$-$C^{*}$-algebras and $G$-equivariant $*$-homomorphisms is said to be a $G$-equivariant extension of $A$ by $B$. The semigroup $Ext_{G}(A,B)$ is then defined to be the set of all equivalence classes of $G$-equivariant extensions of $A$ by $B \otimes \mathcal{K}(\mathcal{H})$, the equivalence relation being generated by unitary equivalence and addition of degenerate elements. Here, $\mathcal{H}$ is the standard unitary representation of $G$, i.e., the countable direct sum of the left regular representation of $G$, $\mathcal{K}(\mathcal{H})$ is the $G$-$C^{*}$-algebra of compact operators on $\mathcal{H}$ equipped with the adjoint action of $G$, and $B \otimes \mathcal{K}(\mathcal{H})$ is equipped with the diagonal action of $G$. When $G$ ceases to be compact, an extension of Kasparov's result was provided by Thomsen:

\begin{theorem}[{\cite[th.~7.1, p.~242]{thomsen:equivariant-kk-and-extension}}] 
\label{thm:main-thomsen}
Let $G$ be a second countable locally compact group, and let $A$ and $B$ be two separable trivially graded $G$-$C^{*}$-algebras. Then
\[
KK_{G}^{1}(A,B) \cong Ext_{G}(A \otimes \mathcal{K}(\mathcal{H}),B)^{-1}.
\]
\end{theorem}

Here, $Ext_{G}(A,B)^{-1}$ denotes the group of invertible elements in the semigroup $Ext_{G}(A,B)$ and again $A \otimes \mathcal{K}(\mathcal{H})$ is equipped with the diagonal action of $G$. When $G$ is compact and $A$ is nuclear, an application of the ($G$-equivariant) Choi--Effros theorem implies that any element in $Ext_{G}(A,B)$ is invertible. The appearance of the amplification factor $\mathcal{K}(\mathcal{H})$ in Thomsen's result may perhaps be perceived as the compensation for the lack of compactness. Recall that when $G$ is compact and $(\mathcal{E},\varphi,F)$ is a $G$-equivariant Kasparov $A$,$B$-bimodule, then $\mathcal{E}$ can be realized as a direct summand of the standard $G$-equivariant Hilbert $B$-module $\mathcal{H}_{B}$, by the Kasparov stabilization theorem. Moreover, an averaging with respect to the Haar measure of $G$ makes $F$ $G$-invariant. When $G$ is not compact, these two facts cease to be true for a general pair of $G$-$C^{*}$-algebras $A$ and $B$ but remains true when $A$ is amplified by the factor $\mathcal{K}(\mathcal{H})$. More precisely, if $(\mathcal{E},\varphi,F)$ is a $G$-equivariant Kasparov $A \otimes\mathcal{K}(\mathcal{H})$,$B$-module then not only can one arrange $\mathcal{E}$ as a direct summand of $\mathcal{H}_{B}$, but one can also find a $G$-equivariant compact perturbation of $F$.

As a continuation of our article (\cite{me-9}), our goal was to extend Thomsen's result to locally compact groupoids, in the context of Le Gall's extension (\cite{legall:equivariant-kk}) of Kasparov theory. It is in fact while trying to understand Thomsen's proof that we were led to the viewpoint as was just mentioned in the last paragraph. Moreover, our viewpoint aligns quite naturally with \cite[cor.~A.4, p.~205]{kasparov-skandalis:bolic-spaces}, which emphasizes properness of the $C^{*}$-algebra $A$. Although our method works equally well for groupoids and quantum groups, we restrict ourselves to groups in this article. Our result then reads as follows.

\begin{theorem} \label{thm:main-this-work}
Let $G$ be a second countable locally compact group, and let $A$ and $B$ be two separable trivially graded $G$-$C^{*}$-algebras. If either $A$ is square-integrable or $B$ is proper then 
\[
KK_{G}^{1}(A,B) \cong Ext_{G}(A,B)^{-1}.
\]
\end{theorem}

Recall that $A$ is said to be square-integrable if it is a direct summand, as a $G$-equivariant Hilbert $A$-module, of the standard $G$-equivariant Hilbert $A$-module $\mathcal{H}_{A}$. It is a fact that $A \otimes \mathcal{K}(\mathcal{H})$ is always square-integrable in this sense and therefore, our result recovers Thomsen's. Moreover, when $G$ is compact, $A$ is then always square-integrable, via, as mentioned above, the Kasparov stabilization theorem. Now recall that $B$ is said to be proper if there is a proper $G$-space $X$ such that $B$ is a $G$-$C_{0}(X)$-algebra. When $G$ is compact, $B$ is always proper as can be seen by taking $X$ to be a point. Under the assumption of square-integrability of $A$ or properness of $B$, given any $G$-equivariant Kasparov $A$,$B$-module $ (\mathcal{E},\varphi,F)$, $\mathcal{E}$ is a direct summand of $\mathcal{H}_{B}$ and there is a $G$-equivariant compact perturbation of $F$. It is perhaps worth mentioning that if $A$ is proper then it is square-integrable.

We note, however, that it is much more natural to define the semigroup $Ext_{G}(A,B)$ by using all $G$-equivariant Hilbert $B$-modules instead of the standard one only. Indeed, the most natural extensions appear in this form, see for example, \cite[def.~8.2, p.~71]{higson-kasparov:e-theory}. Moreover, Kasparov, in \cite[rem.~2, p.~562]{kasparov:operator-k}, notes that the two descriptions coincide, thanks to the stabilization map $B \rightarrow B \otimes \mathcal{K}(\mathcal{H})$, $b \mapsto b \otimes p$, where $p$ is a $G$-invariant rank-one projection in $\mathcal{K}(\mathcal{H})$, albeit when $G$ is compact. This viewpoint shall be taken up in a forthcoming work. 

We end this introduction by briefly describing the organization of this article. In sec.~\ref{sec:prereq}, we gather the necessary background material on Kasparov theory and extension theory. This section is rather long, owing to our aim of being as self-contained as possible. In sec.~\ref{sec:main-results}, we prove our main results. We begin with a quick overview of square-integrability and its relation to $KK$-theory, followed by one-half of the main results. We end this section by reminding the reader of the basic facts related to properness and by proving the remaining half of the main results.

\section*{Generative ai statement}
The authors attest that no generative \textsc{AI} was used to prepare this article, either in generating the mathematical ideas that this article contains or in writing/checking the English language used to craft this article.

\section*{Acknowledgments} 
The first author was supported by the National Science Center, Poland, through the WEAVE-UNISONO grant no. 2023/05/Y/ST1/00046. He would also like to take this opportunity to express his deep appreciation to Chiara Cagnoli who held out a hand when one was so dearly needed.

\section*{Notation} 
For an object $X$ in some category, $\iota_X$ denotes the identity morphism of $X$, with the understanding that when there is no chance of confusion, the subscript shall be dropped. The norm-closed linear span of a subset $S$ of a Banach space is denoted by $[S]$. Following Arveson, any projection to a quotient is denoted by $y \mapsto \dot{y}$.

\section{Prerequisites}\label{sec:prereq}
This section summarizes some of the basic definitions concerning equivariant $KK$-theory and $C^*$-extensions. 

\subsection*{A rapid overview of equivariant $KK$-theory}
We begin by fixing some notations, and then we recall the basic definitions  and some necessary results. We shall closely follow \cite{baaj-skandalis:equivariant-kk}, \cite{kasparov:operator-k}, \cite{kasparov:equivariant-kk} and \cite{kasparov:conspectus}. The reader is urged to consult \cite{blackadar:book-k-theory} as well. We shall, however, give further references as we proceed.

Fix a second countable locally compact group $G$. Suppose $B$ is a $C^*$-algebra equipped with an action of $G$ via automorphisms. An element $b \in B$ is said to be $G$-continuous if the map $G \rightarrow B$, $s \mapsto s(b)$ is norm-continuous. The $C^{*}$-algebra $B$ is said to be a $G$-$C^*$-algebra if all its elements are $G$-continuous. Write $B[0,1]$ for $C([0,1],B)$ which inherits a $G$-action as follows: for $f \in B[0,1]$, $s \in G$ and $t \in [0,1]$, set $[s(f)](t)=s(f(t))$. The evaluation map, for a given $t \in [0,1]$, $\varepsilon_{t} : B[0,1] \rightarrow B$, $f \mapsto f(t)$ is a $G$-equivariant $*$-homomorphism. If $B$ is a $G$-$C^{*}$-algebra then so is $B[0,1]$. When $B$ is graded by grading $\gamma$, it is always assumed that for $s \in G$ and $b \in B$, $\gamma(s(b))=s(\gamma(b))$, i.e., $\gamma$ commutes with the $G$-action. In this case, $B[0,1]$ inherits a grading given by $[\gamma(f)](t)=\gamma(f(t))$, $f \in B[0,1]$ and $t \in [0,1]$. When $\gamma=\iota$, the grading is said to be trivial. As is customary, the letter $\gamma$ is used for all grading operators, be it for $C^{*}$-algebras, Hilbert spaces or Hilbert $C^{*}$-modules.

If $B$ is a $G$-$C^*$-algebra a Hilbert $B$-module $\mathcal{E}$ is said to be $G$-equivariant if it is equipped with an action of $G$ via linear automorphisms satisfying the following two conditions: firstly, for $s \in G$, $b \in B$ and $x \in \mathcal{E}$, $s(xb)=s(x)s(b)$ and $\left\langle s(x),s(y) \right\rangle=s(\left\langle x,y \right\rangle)$; and secondly, the map $G \rightarrow \mathcal{E}$, $s \mapsto s(x)$ is norm-continuous for each $x \in \mathcal{E}$. In this case, the $C^*$-algebra $\mathcal{L}(\mathcal{E})$ of adjointable operators on $\mathcal{E}$ inherits a $G$-action as follows: for $s \in G$, $T \in \mathcal{L}(\mathcal{E})$, and $x \in \mathcal{E}$, 
\[
[s(T)](x)=s\left(T\left(s^{-1}(x)\right)\right);
\]it is usually not norm-continuous; the closed two-sided ideal $\mathcal{K}(\mathcal{E})$ of compact operators on $\mathcal{E}$ is $G$-invariant, which makes it into a $G$-$C^{*}$-algebra; similar remarks apply to the multiplier algebra $\mathcal{M}(B)$ of $B$. When $\mathcal{E}$ is graded by grading $\gamma$, in this situation as well, it is always assumed that for $s \in G$ and $x \in \mathcal{E}$, $\gamma(s(x))=s(\gamma(x))$, i.e., $\gamma$ commutes with the $G$-action. If $\mathcal{F}$ is a graded $G$-equivariant Hilbert $B[0,1]$-module, write, $\mathcal{F}_{t}$ for the graded $G$-equivariant Hilbert $B$-module $\mathcal{F} \otimes_{\varepsilon_{t}} B$. Moreover, write $\varepsilon_{t} : \mathcal{L}(\mathcal{F}) \rightarrow \mathcal{L}(\mathcal{F}_{t})$, by a slight abuse of notation, for the graded $G$-equivariant $*$-homomorphism given by $T \mapsto T \otimes_{\varepsilon_{t}} \iota$, whereas for $\varepsilon_{t}(T)$, write $T_{t}$ simply.

Fix a left Haar measure $ds$ of $G$ and equip $L^{2}(G)$ with the left regular representation $\lambda$, i.e., for $s,t \in G$ and $x \in L^{2}(G)$, 
\[
[\lambda_{s}(x)](t)=x\left(s^{-1}t\right).
\]Write
\[ 
\mathcal{H}=L^{2}(G) \oplus L^{2}(G) \oplus \cdots,
\]
equipped with the unitary representation of $G$ given, for $(x_{1},x_{2},\cdots) \in \mathcal{H}$ and $s \in G$, by 
\[
s(x_{1},x_{2},\cdots)=\left(\lambda_{s}(x_{1}),\lambda_{s}(x_{2}),\cdots\right).
\]In other words, if $\mathcal{H}_{0}$ is a separable Hilbert space equipped with the trivial representation of $G$, then (see \cite[def.~2, p.~129]{bourbaki:book-integration-1-4})
\[
\mathcal{H}=L^{2}\left(G,\mathcal{H}_{0}\right),
\]equipped with the unitary representation of $G$ given, for $x \in L^{2}(G,\mathcal{H}_{0})$ and $s,t \in G$, by 
\[
[s(x)](t)=x\left(s^{-1}t\right).
\]It is always assumed that $\mathcal{H}$ is trivially graded (i.e., $\gamma=\iota$) and write
\[ 
\hat{\mathcal{H}}=\mathcal{H} \oplus -\mathcal{H},
\]where $-\mathcal{H}$ is $\mathcal{H}$ equipped with the grading $-\iota$.  For a $G$-$C^{*}$-algebra $B$, $L^{2}(G,B)$ is made into a $G$-equivariant Hilbert $B$-module as follows: given $x \in L^{2}(G,B)$ and $s,t \in G$, set
\[
[s(x)](t)=s\left(x\left(s^{-1}t\right)\right).
\]Write 
\[
\mathcal{H}_{B}=L^{2}(G,B) \oplus L^{2}(G,B) \oplus \cdots,
\]and set,
\[
s(x_{1},x_{2},\cdots)=\left(s(x_{1}),s(x_{2}),\cdots\right),
\]for $s \in G$ and $(x_{1},x_{2},\cdots) \in \mathcal{H}_{B}$. In other words, if $\mathcal{H}_{0}$ is a separable Hilbert space equipped with the trivial representation of $G$ and $B \otimes \mathcal{H}_{0}$ is made into a $G$-equivariant Hilbert $B$-module by 
\[
s(b \otimes \xi)=s(b) \otimes \xi,
\]for $b \otimes \xi \in B \otimes \mathcal{H}_{0}$ and $s \in G$, then 
\[
\mathcal{H}_{B}=L^{2}\left(G,B \otimes \mathcal{H}_{0}\right),
\]which is made into a $G$-equivariant Hilbert $B$-module as follows:
\[
[s(x)](t)=s\left(x\left(s^{-1}t\right)\right),
\]for $s, t \in G$ and $x \in L^{2}(G,B\otimes\mathcal{H}_{0})$. When $B$ is graded, $\mathcal{H}_{B}$ is graded by 
\[
\gamma(x_{1},x_{2},\cdots)=\left(\gamma(x_{1}),\gamma(x_{2}),\cdots\right),\] $(x_{1},x_{2},\cdots) \in \mathcal{H}_{B}$, and write
\[ 
\hat{\mathcal{H}}_{B}=\mathcal{H}_{B} \oplus - \mathcal{H}_{B},
\]where $-\mathcal{H}_{B}$ is $\mathcal{H}_{B}$ equipped with grading $-\gamma$. The following fact is a corollary of the well-known Kasparov stabilization theorem (\cite[p.~151]{kasparov:equivariant-kk}) and the infinite sum trick (\cite[prop.~5.5]{kasparov-skandalis:bolic-spaces}).

\begin{proposition}\label{prop:triviality}
Let $B$ be a graded $G$-$C^{*}$-algebra and let $\mathcal{E}$ be a countably generated graded $G$-equivariant Hilbert $B$-module. If there is a $G$-invariant isometry 
\[
\mathcal{E} \rightarrow L^{2}(G,\mathcal{E})
\]in degree zero then there is a $G$-invariant unitary isomorphism 
\[
\mathcal{E} \oplus \hat{\mathcal{H}}_{B} \cong \hat{\mathcal{H}}_{B}
\]in degree zero.
\end{proposition}

Let $\hat{\mathcal{H}}_{B}^{*}$ be the dual of $\hat{\mathcal{H}}_B$, and write 
\[
\iota^* \colon B \rightarrow \mathcal{K}\left(\hat{\mathcal{H}}_B^*\right)
\]for the canonical graded $G$-equivariant isomorphism, dual to the identity \[
\iota \colon \mathcal{K}\left(\hat{\mathcal{H}}_B\right) \rightarrow \mathcal{L}\left(\hat{\mathcal{H}}_B\right),
\]obtained from imprimitivity.

\begin{definition} 
Let $A$ and $B$ be two graded $G$-$C^{*}$-algebras.
\begin{itemize}
\item A pair $(\mathcal{E},\varphi)$, consisting of a graded $G$-equivariant Hilbert $B$-module $\mathcal{E}$ and a representation $\varphi : A \rightarrow \mathcal{L}(\mathcal{E})$, is said to be a graded $G$-equivariant $A$,$B$-bimodule if $\varphi$ is graded and $G$-equivariant (i.e., $\varphi(s(a))=s(\varphi(a))$, for $a \in A$ and $s \in G$), and $\mathcal{E}$ is countably generated as a Hilbert $B$-module.
\item A $G$-equivariant Kasparov $A$,$B$-bimodule is a triple $(\mathcal{E},\varphi,F)$ consisting of a graded $G$-equivariant $A$,$B$-bimodule $(\mathcal{E},\varphi)$ and a $G$-continuous $F \in \mathcal{L}(\mathcal{E})$ of degree one (i.e., $F\gamma=-\gamma F$) such that $[\varphi(a),F]$, $\varphi(a)(F^{2}-1)$, $\varphi(a)(F-F^{*})$ and $\varphi(a)(s(F)-F)$ belong to $\mathcal{K}(\mathcal{E})$ for each $a \in A$ and $s \in G$.
\item Two $G$-equivariant Kasparov $A$,$B$-bimodules $(\mathcal{E},\varphi,F)$ and $(\mathcal{E}',\varphi',F')$ are unitarily equivalent if there is a $G$-invariant unitary $U \in \mathcal{L}(\mathcal{E},\mathcal{E}')$ of degree zero (i.e., $U\gamma=\gamma U$) such that $U\varphi(a)=\varphi'(a)U$ for each $a \in A$ and $UF=F'U$. The set of unitary equivalence classes of $G$-equivariant Kasparov $A$,$B$-bimodules is denoted by $\mathbb{E}_{G}(A,B)$.
\item An element $(\mathcal{E},\varphi,F) \in \mathbb{E}_{G}(A,B)$ is degenerate if $[\varphi(a),F]$, $\varphi(a)(F^{2}-1)$, $\varphi(a)(F-F^{*})$, $\varphi(a)(s(F)-F)$ are $0$ for each $a \in A$ and $s \in G$. The set of all degenerate elements in $\mathbb{E}_{G}(A,B)$ is denoted by $\mathbb{D}_{G}(A,B)$.
\item A homotopy is an element in $\mathbb{E}_{G}(A,B[0,1])$.
\end{itemize}
\end{definition}

A homotopy $(\mathcal{E},\varphi,F) \in \mathbb{E}_{G}(A,B[0,1])$ gives rise to a path $(\mathcal{E}_{t},\varphi_{t},F_{t})_{t \in [0,1]}$ in $\mathbb{E}_{G}(A,B)$, where $\varphi_{t}=\varepsilon_{t}\circ \varphi$.

\begin{definition} 
Let $A$ and $B$ be two graded $G$-$C^{*}$-algebras. The $G$-equivariant Kasparov group $KK_{G}(A,B)$ is defined to be the set of homotopy classes of elements in $\mathbb{E}_{G}(A,B)$.
\end{definition}

Write $[(\mathcal{E},\varphi,F)]$ for the class of $(\mathcal{E},\varphi,F) \in \mathbb{E}_{G}(A,B)$ in $KK_{G}(A,B)$. Given two elements $[(\mathcal{E},\varphi,F)]$ and $[(\mathcal{E}',\varphi',F')]$ in $KK_{G}(A,B)$, their sum is defined to be the class
\[ 
[(\mathcal{E} \oplus \mathcal{E}',\varphi \oplus \varphi',F \oplus F')];
\]this is well-defined and makes $KK_{G}(A,B)$ into an abelian group, with identity the class of $0$-module $[(0,0,0)]$.

Given $(\mathcal{E},\varphi,F)$ and $(\mathcal{E},\varphi,F')$ in $\mathbb{E}_{G}(A,B)$, they are said to be compact perturbation of each other if $\varphi(a)(F-F')$ is in $\mathcal{K}(\mathcal{E})$ for each $a \in A$. An operator homotopy is a family $(\mathcal{E},\varphi,F_{t})_{t \in [0,1]}$ such that $(\mathcal{E},\varphi,F_{t})$ belongs to $\mathbb{E}_{G}(A,B)$ for each $t \in [0,1]$ and $t \mapsto F_{t}$ is norm-continuous. It is an easy fact that if $(\mathcal{E},\varphi,F)$ and $(\mathcal{E},\varphi,F')$ are compact perturbation of each other then they are operator homotopic, see \cite[prop.~17.2.5]{blackadar:book-k-theory}. We define $\tilde{K}K_{G}(A,B)$ to be the set of equivalence classes of elements in $\mathbb{E}_{G}(A,B)$, for the equivalence relation $\sim$: $(\mathcal{E}_{1},\varphi_{1},F_{1}) \sim (\mathcal{E}_{2},\varphi_{2},F_{2})$ if there are $(\mathcal{E}'_{1},\varphi'_{1},F'_{1})$ and $(\mathcal{E}'_{2},\varphi'_{2},F'_{2})$ in $\mathbb{D}_{G}(A,B)$ such that $(\mathcal{E}_{1},\varphi_{1},F_{1}) \oplus (\mathcal{E}'_{1},\varphi'_{1},F'_{1})$ and $(\mathcal{E}_{2},\varphi_{2},F_{2}) \oplus (\mathcal{E}'_{2},\varphi'_{2},F'_{2})$ are operator homotopic. The set $\tilde{K}K_{G}$ is an abelian group and it is a deep fact that it is, when $A$ is separable, isomorphic to $KK_{G}(A,B)$, see \cite[rem~5.11, no.~2]{baaj-skandalis:equivariant-kk}. We shall need the following lemma, whose proof is identical to that of \cite[$\S$6, lem.~1]{kasparov:operator-k}.

\begin{lemma}\label{lem:invarinat-unitary}
Let $A$ and $B$ be two graded $G$-$C^*$-algebras, and let 
\[
\left(\hat{\mathcal{H}}_{B},\varphi,F_{t}\right)_{t \in [0,1]}
\]be an operator homotopy such that $F_t$ is $G$-invariant for each $t \in [0,1]$. Then there exists a norm-continuous function 
\[
u \colon [0,1] \rightarrow \mathcal{L}\left(\hat{\mathcal{H}}_{B}\right)
\]satisfying the following conditions:
\begin{itemize}
\item for each $t \in [0,1]$, $u_t$ is an $G$-invariant unitary of degree zero with $u_0=\iota$;
\item for each $t \in [0,1]$ and for each $a \in A$, 
\[
[u_{t},\varphi(a)] \in \mathcal{K}\left(\hat{\mathcal{H}}_{B}\right);
\]
\item for each $t \in [0,1]$ and for each $a \in A$, 
\[
\varphi(a)(F_tu_t-u_tF_0) \in \mathcal{K}\left(\hat{\mathcal{H}}_{B}\right).
\]
\end{itemize}
\end{lemma}

Let $\mathbb{C}_{(1)}$ be the Clifford algebra of $\mathbb{R}$, i.e., the $C^{*}$-algebra $\mathbb{C} \oplus \mathbb{C}$ equipped with the trivial $G$-action and the grading $\gamma(a,b)=(b,a)$, $(a,b) \in \mathbb{C} \oplus \mathbb{C}$.

\begin{definition}
Let $A$ and $B$ be two graded $G$-$C^{*}$-algebras. We define 
\[
KK^{n}_{G}(A,B)=KK_{G}^{n-1}\left(A,B \hat{\otimes}\mathbb{C}_{(1)}\right),
\]for a positive integer $n$.
\end{definition}

When the $G$-$C^*$-algebra $B$ is trivially graded (or the grading $\gamma$ is conjugation with respect to an element in $\mathcal{M}(B$)), the graded $G$-$C^*$-algebra $B \hat{\otimes} \mathbb{C}_{(1)}$ is identified with $B \oplus B$, equipped with the grading $\gamma(a,b)=(b,a)$, $(a,b) \in B \oplus B$. In that case, $B \hat{\otimes} \mathbb{C}_{(1)}$ is usually denoted by $B_{(1)}$. We record the following fact, to be used in the next section, whose proof is identical to the first half of the proof of \cite[$\S$7, lem. 2, p. 561]{kasparov:operator-k}.

\begin{lemma}\label{lem:clifford}
If $B$ is a trivially graded $G$-$C^*$-algebra then there is a graded $G$-equivariant $*$-isomorphism 
\[
\mathcal{L}\left(\hat{\mathcal{H}}_{B_{(1)}}\right) \cong \mathcal{L}(\mathcal{H}_{B})_{(1)}.
\]
\end{lemma}

Thus if 
\[
F \in \mathcal{L}\left(\hat{\mathcal{H}}_{B_{(1)}}\right)
\]is of degree one then it is of the form $(F',-F')$ for some unique $F' \in \mathcal{L}(\mathcal{H}_{B})$. Moreover, if $A$ is another trivially graded $G$-$C^*$-algebra and 
\[
\varphi \colon A \rightarrow \mathcal{L}\left(\hat{\mathcal{H}}_{B_{(1)}}\right)
\]is a graded $G$-equivariant $*$-homomorphism then it is of the form $(\varphi',\varphi')$ for some unique $G$-equivariant $*$-homomorphism $\varphi' \colon A \rightarrow \mathcal{L}(\mathcal{H}_{B})$. Similar remarks apply to arbitrary graded $G$-equivariant Hilbert $B_{(1)}$-modules.

Although we shall not need the full power of Kasparov intersection product, we need one of its ingredients, namely the notion of a connection, which is recalled below. Given two graded $G$-$C^{*}$-algebras $A$ and $B$, a graded $G$-equivariant Hilbert $A$-module $\mathcal{E}$, and a graded $G$-equivariant $A$,$B$-bimodule $(\mathcal{F},\varphi)$, define, for each $x \in \mathcal{E}$,
\[
\theta_{x} \colon \mathcal{F} \rightarrow \mathcal{E} \hat{\otimes}_{\varphi} \mathcal{F}, \quad y \mapsto x \hat{\otimes}_{\varphi} y.
\]The adjoint of $\theta_{x}$ is then given by
\[
\theta_{x}^{*} \colon \mathcal{E} \hat{\otimes}_{\varphi} \mathcal{F} \rightarrow \mathcal{F}, \quad x' \hat{\otimes}_{\varphi} y \mapsto \varphi\left(\left\langle x,x' \right\rangle\right)(y).
\]

\begin{definition}
Let $A$ and $B$ be two graded $G$-$C^{*}$-algebras. Let $\mathcal{E}$ be a graded $G$-equivariant Hilbert $A$-module, let $(\mathcal{F},\varphi)$ be a graded $G$-equivariant Hilbert $A$,$B$-bimodule, and let $F \in \mathcal{L}(\mathcal{F})$ be an operator of degree $\partial(F)$. An operator
\[
F' \in \mathcal{L}\left(\mathcal{E} \hat{\otimes}_{\varphi} \mathcal{F}\right)
\]of degree $\partial(F')$ is said to be an $F$-connection if the following conditions are satisfied: for each $x \in \mathcal{E}$ of degree $\partial(x)$,
\[
\theta_{x}\circ F - (-1)^{\partial(x)\partial(F)}F'\circ \theta_{x} \in \mathcal{K}\left(\mathcal{F},\mathcal{E} \hat{\otimes}_{\varphi}\mathcal{F}\right),
\]and
\[
F \circ \theta_{x}^{*} - (-1)^{\partial(x)\partial(F)}\theta_{x}^{*}\circ F' \in \mathcal{K}\left(\mathcal{E} \hat{\otimes}_{\varphi}\mathcal{F},\mathcal{F}\right).
\]
\end{definition}

An element $(\mathcal{E},\varphi,F) \in \mathbb{E}_{G}(A,B)$ is said to be essential if $\varphi$ is nondegenerate, i.e., $[\varphi(A)\mathcal{E}]=\mathcal{E}$. Write
\[
\mathcal{E}_{\mathrm{es}}=A \hat{\otimes}_{\varphi} \mathcal{E} \cong [\varphi(A)\mathcal{E}],
\]and
\[
\varphi_{\mathrm{es}} \colon A \rightarrow \mathcal{L}(\mathcal{E}_{\mathrm{es}}), \quad a \mapsto a \hat{\otimes}_{\varphi} \iota.
\]Then one has the following fact stating that any $G$-equivariant Kasparov $A$,$B$-module is homotopic to an essential one (\cite[lem.~2.8]{kasparov:equivariant-kk}).

\begin{lemma}\label{lem:ess.conn.}
Let $A$ and $B$ be two separable graded $G$-$C^{*}$-algebras. If $(\mathcal{E},\varphi,F) \in \mathbb{E}_{G}(A,B)$ then there is an $F$-connection $F_{\mathrm{es}} \in \mathcal{L}(\mathcal{E}_{\mathrm{es}})$ such that $(\mathcal{E}_{\mathrm{es}},\varphi_{\mathrm{es}},F_{\mathrm{es}}) \in \mathbb{E}_G(A,B)$ and it is homotopic to $(\mathcal{E},\varphi,F)$.
\end{lemma}

We shall also need the following easy fact.

\begin{lemma}[{\cite[lem.~3.1]{meyer:equivariant-kk}}]\label{lem:inv.conn.}
Let $A$ and $B$ be two separable graded $G$-$C^*$-algebras, and let $(\mathcal{E},\varphi,F) \in \mathbb{E}_{G}(A,B)$ be essential. Then the identification 
\[
\hat{\mathcal{H}}_A \hat{\otimes}_{\varphi} \mathcal{E} \cong \mathcal{E} \hat{\otimes} \hat{\mathcal{H}}
\] makes $F \hat{\otimes} \iota$ into a $G$-equivariant $F$-connection on $\hat{\mathcal{H}}_A \hat{\otimes}_{\varphi} \mathcal{E}$ so that 
\[
\left(\hat{\mathcal{H}}_{A}\hat{\otimes}_{\varphi}\mathcal{E},\iota\hat{\otimes}_{\varphi}\iota,F\hat{\otimes}\iota\right) \in \mathbb{E}_{G}\left(\mathcal{K}(\hat{\mathcal{H}}_{A}),B\right).
\]
\end{lemma}

\subsection*{Equivariant extensions}
We now recall some of the basic definitions concerning equivariant extensions and the semigroup $Ext_G$. We shall closely follow \cite{kasparov:operator-k} and \cite{thomsen:equivariant-kk-and-extension}. But the reader is urged to consult \cite{blackadar:book-k-theory}.

Given a pair of trivially graded $G$-$C^*$-algebras $A$ and $B$, a $G$-equivariant extension of $A$ by $B$ is a short exact sequence
\begin{equation}
0 \rightarrow B \rightarrow E \rightarrow A \rightarrow 0 \tag{$\eta$}
\end{equation}
of $G$-$C^*$-algebras and $G$-equivariant $*$-homomorphisms. It is a fact that the $G$-equivariant extension $\eta$ is completely described by its Busby invariant $\mu(\eta)$, which is a $G$-equivariant $*$-homomorphism $\mu(\eta) \colon A \rightarrow \mathcal{Q}(B)$, i.e., $\mu(s(a))=\dot{s}\mu(a)\dot{s}^*$, see \cite[th.~2.1~and~th.~2.2]{thomsen:equivariant-kk-and-extension}. Here $\mathcal{Q}(B)$ is the Calkin algebra $\mathcal{M}(B)/B$. By a slight abuse of notation, we shall therefore call a $G$-equivariant $*$-homomorphism $\mu \colon A \rightarrow \mathcal{Q}(B)$ a $G$-equivariant extension of $A$ by $B$.

\begin{definition}
Let $A$ and $B$ two trivially graded $G$-$C^*$-algebras.
\begin{itemize}
\item Two $G$-equivariant extensions $\mu \colon A \rightarrow \mathcal{Q}(B \otimes \mathcal{K}(\mathcal{H}))$ and $\mu' \colon A \rightarrow \mathcal{Q}(B \otimes \mathcal{K}(\mathcal{H}))$ are said to be unitarily equivalent if there is a $G$-invariant unitary $u \in \mathcal{M}(B \otimes \mathcal{K}(\mathcal{H}))$ such that $\mu'(a)=\dot{u}\mu(a)\dot{u}^{*}$ for each $a \in A$. The set of unitary equivalence classes of $G$-equivariant extensions of $A$ by $B \otimes \mathcal{K}(\mathcal{H})$ is denoted by $\mathcal{E}xt_{G}(A,B)$.
\item A $G$-equivariant extension $\mu \colon A \rightarrow \mathcal{Q}(B \otimes \mathcal{K}(\mathcal{H}))$ is degenerate if there is a $G$-equivariant $*$-homomorphism $\varphi \colon A \rightarrow \mathcal{M}(B \otimes \mathcal{K}(\mathcal{H}))$ such that $\dot{\varphi}=\mu$. The set of all degenerate elements in $\mathcal{E}xt_{G}(A,B)$ is denoted by $\mathcal{D}xt_{G}(A,B)$.
\end{itemize}
\end{definition}

Fix $G$-invariant isometries $v_{1}, v_{2} \in \mathcal{M}(B \otimes \mathcal{K}(\mathcal{H}))$ such that $v_{1}v_{1}^{*}+v_{2}v_{2}^{*}=1$ which exist since there is a $G$-equivariant unitary isomorphism $\mathcal{H} \oplus \mathcal{H} \cong \mathcal{H}$. Given two elements $\mu$ and $\mu'$ in $\mathcal{E}xt_{G}(A,B)$, their sum $\mu \oplus \mu'$ is defined as follows: for each $a \in A$, we set
\[
(\mu \oplus \mu')(a)=\dot{v}_{1}\mu(a)\dot{v}_{1}^{*}+\dot{v}_{2}\mu'(a)\dot{v}_{2}^{*};
\]this is well-defined and makes $\mathcal{E}xt_{G}(A,B)$ into an abelian semigroup, see \cite[lem.~3.1]{thomsen:equivariant-kk-and-extension}. We define $Ext_{G}(A,B)$ to be the set of equivalence classes of elements in $\mathcal{E}xt_{G}(A,B)$, for the equivalence relation $\sim$: $\mu_{1} \sim \mu_{2}$ if there are $\mu_{1}'$ and $\mu_{2}'$ in $\mathcal{D}xt_{G}(A,B)$ such that $\mu_{1} \oplus \mu_{1}'=\mu_{2} \oplus \mu_{2}'$ in $\mathcal{E}xt_{G}(A,B)$. Note that the equivalence relation $\sim$ is tailored to make all the degenerate elements equal in $Ext_{G}(A,B)$, which gives the $0$-element. A $G$-equivariant extension $\mu \colon A \rightarrow \mathcal{Q}(B \otimes \mathcal{K}(\mathcal{H}))$ is invertible if there is another $G$-equivariant extension $\mu' \colon A \rightarrow \mathcal{Q}(B \otimes \mathcal{K}(\mathcal{H}))$ such that $\mu \oplus \mu'$ is unitarily equivalent to a degenerate extension.

\begin{definition}
Let $A$ and $B$ two trivially graded $G$-$C^*$-algebras. The $G$-equivariant group of extensions $Ext_{G}(A,B)^{-1}$ is defined to be the set of all invertible elements in $Ext_{G}(A,B)$.
\end{definition}

In concluding this section, we remark that Thomsen, in \cite{thomsen:equivariant-kk-and-extension}, defines unitary equivalence using $G$-continuous unitaries instead of $G$-invariant unitaries as we have done here. It is not clear how Thomsen's definition recovers that of Kasparov's, see \cite[$\S$7, def.~1, p.~559]{kasparov:operator-k}. Moreover, when $G$ is compact, a $G$-equivariant extension is invertible if and only if it is semi-split, equivariantly or not. In the presence of nuclearity, an application of the Choi--Effros theorem then yields that any $G$-equivariant extension is invertible. However, beyond the compact situation, some care must be exercised. 

\section{The main results}\label{sec:main-results}
This section contains the main results of this article. We first extend \cite[$\S$7, def.~3, p.~560]{kasparov:operator-k} and prove the corresponding \cite[$\S$7, lem.~2]{kasparov:operator-k} to the case of not-necessarily-compact group actions. Then we proceed to prove the analogue of \cite[$\S$7, lem.~1, no.~2, p.~560]{kasparov:operator-k}, that will lead us to the main theorem.

\begin{definition}
Let $A$ be a separable trivially graded $G$-$C^*$-algebra. It is said to be square-integrable if there is a $G$-invariant isometry $A \rightarrow \mathcal{H}_A$, where $A$ is viewed as a $G$-equivariant Hilbert $A$-module. 
\end{definition}

Several remarks are in order. Firstly, the above definition is designed so as to lead to our main results rather quickly without the need to appeal to general theorems. However, the reader is urged to consult \cite{buss-echterhoff:rieffel-proper}, \cite{exel:morita-rieffel}, \cite{rieffel:proper-actions-short} and \cite{rieffel:proper-actions-long} for some of the intricacies and for further references. In fact, the separable trivially graded $G$-$C^*$-algebra $A$ is square-integrable if and only if it is proper in the sense given in \cite{meyer:equivariant-kk}, by th. 8.5 therein. Secondly, since $\mathbb{Z}/2$ is compact, square-integrability is grading agnostic, i.e., a separable graded $G$-$C^*$-algebra $A$ is square-integrable if and only if it is square-integrable as a trivially graded $G$-$C^*$-algebra. Third, if $A$ and $B$ are two $G$-equivariantly $*$-isomorphic (via, say, $\varphi$) separable (say trivially graded) $G$-$C^*$-algebras, and if $A$ is square-integrable then so is $B$, as can be seen as follows:
\[
B \cong A \otimes_{\varphi} B \rightarrow \mathcal{H}_A \otimes_{\varphi} B \cong \mathcal{H}_B,
\]which yields the required $G$-invariant isometry. Moreover, such an $A$ has property $AE$, i.e., for all separable graded $G$-$C^*$-algebra $B$ and all essential $G$-equivariant Kasparov $A$,$B$-bimodule $(\mathcal{E},\varphi,F)$, there is a $G$-equivariant compact perturbation $F'$ of $F$ and a $G$-equivariant unitary isomorphism 
\[
\mathcal{E} \oplus \hat{\mathcal{H}}_{B} \cong \hat{\mathcal{H}}_{B}
\]in degree zero, as we shall sketch below. Conversely, if $A$ has property $AE$ then it is square-integrable which can be seen by using 
\[
\left(\hat{\mathcal{H}}_A^*,\iota^*,0\right) \in \mathbb{E}_G\left(A,\mathcal{K}\left(\hat{\mathcal{H}}_A\right)\right),
\]which is, by definition, essential, and the fact mentioned above that square-integrability is $G$-equivariant $*$-isomorphism agnostic.

\begin{definition}[{\cite[sec.~3]{meyer:equivariant-kk}}]
Let $A$ and $B$ be two graded $G$-$C^{*}$-algebras.
\begin{itemize}
\item A $G$-equivariant Kasparov $A$,$B$-bimodule $(\mathcal{E},\varphi,F)$ is said to be special if $F$ is $G$-invariant and there is a $G$-equivariant unitary isomorphism 
\[
\mathcal{E} \oplus \hat{\mathcal{H}}_{B} \cong \hat{\mathcal{H}}_{B}
\]in degree zero.
\item We say two special $G$-equivariant Kasparov $A$,$B$-bimodules $(\mathcal{E},\varphi,F)$ and $(\mathcal{E}',\varphi',F')$ are unitarily equivalent if there is a $G$-equivariant unitary $U \in \mathcal{L}(\mathcal{E},\mathcal{E}')$ of degree $0$ such that $U\varphi(a)=\varphi'(a)U$ for each $a \in A$ and $UF=F'U$. We shall write $\mathbb{E}_{s,G}(A,B)$ for the set of unitary equivalence classes of special $G$-equivariant Kasparov $A$,$B$-bimodules.
\item A special homotopy is an element in $\mathbb{E}_{s,G}(A,B[0,1])$.
\item The special $G$-equivariant Kasparov group $KK_{s,G}(A,B)$ is defined to be the set of special homotopy classes of elements in $\mathbb{E}_{s,G}(A,B)$.
\end{itemize}
\end{definition}

Again some remarks are in order. Firstly, Meyer in {\cite[sec.~3]{meyer:equivariant-kk}} requires the Fredholm operator to be a symmetry in a special Kasparov triple. However, for our purposes it is enough that it be $G$-invariant. Secondly, note that there is a canonical (set) map $KK_{s,G}(A,B) \rightarrow KK_{G}(A,B)$ and it is bijective if $A$ is square-integrable.

\begin{theorem}[{\cite[prop.~3.4~and~prop.~8.6]{meyer:equivariant-kk}}] \label{thm:Meyer}
Let $A$ and $B$ be two separable graded $G$-$C^{*}$-algebras. If $A$ is square-integrable then the canonical map $KK_{s,G}(A,B) \rightarrow KK_{G}(A,B)$ is bijective.
\end{theorem}

\begin{proof}[{Sketch of proof}]
Fix a $G$-invariant isometry 
\[
\chi \colon A \rightarrow \hat{\mathcal{H}}_A.
\]Define
\[
\kappa \colon \hat{\mathcal{H}}_A^* \rightarrow \mathcal{K}\left(\hat{\mathcal{H}}_A\right) \cong \hat{\mathcal{H}}_A \hat{\otimes}_{\iota^*} \hat{\mathcal{H}}_A^*, \quad f \mapsto \chi \circ f,
\]which is again a $G$-invariant isometry. Let $(u_n)_{n \in \mathbb{N}}$ be an approximate unit in $A$. Then it is easy to show that 
\[
\kappa=\lim_n \theta_{\chi(u_n)},
\]where the limit is taken in the strict topology. Let $(\mathcal{E},\varphi)$ be a $G$-equivariant $A$,$B$-bimodule and let
\[
F \in \mathcal{L}\left(\hat{\mathcal{H}}_A \hat{\otimes}_{\varphi}\mathcal{E}\right).
\]Using the identification 
\[
\hat{\mathcal{H}}_A \hat{\otimes}_{\varphi}\mathcal{E} \cong \hat{\mathcal{H}}_A \hat{\otimes}_{\iota^*} \hat{\mathcal{H}}_A^* \hat{\otimes}_{\iota}\hat{\mathcal{H}}_A \hat{\otimes}_{\varphi}\mathcal{E},
\]regard
\[
F \in \mathcal{L}\left(\hat{\mathcal{H}}_A \hat{\otimes}_{\iota^*} \hat{\mathcal{H}}_A^* \hat{\otimes}_{\iota}\hat{\mathcal{H}}_A \hat{\otimes}_{\varphi}\mathcal{E}\right).
\]Define 
\[
\mathrm{Av}(F) \in \mathcal{L}\left(\hat{\mathcal{H}}_A^* \hat{\otimes}_{\iota}\hat{\mathcal{H}}_A \hat{\otimes}_{\varphi}\mathcal{E}\right), \quad \mathrm{Av}(F)=(\kappa^* \hat{\otimes} \iota) \circ F \circ (\kappa \hat{\otimes} \iota),
\]i.e., $\mathrm{Av}(F)$ is the compression
\[
\begin{tikzcd}
\hat{\mathcal{H}}_A^* \hat{\otimes}_{\iota}\hat{\mathcal{H}}_A \hat{\otimes}_{\varphi}\mathcal{E} \arrow[r,"\kappa\hat{\otimes}\iota"] \arrow[d,"\mathrm{Av}(F)"] & \hat{\mathcal{H}}_A \hat{\otimes}_{\iota^*} \hat{\mathcal{H}}_A^* \hat{\otimes}_{\iota}\hat{\mathcal{H}}_A \hat{\otimes}_{\varphi}\mathcal{E} \arrow[d,"F"]\\
\hat{\mathcal{H}}_A^* \hat{\otimes}_{\iota}\hat{\mathcal{H}}_A \hat{\otimes}_{\varphi}\mathcal{E} & \hat{\mathcal{H}}_A \hat{\otimes}_{\iota^*} \hat{\mathcal{H}}_A^* \hat{\otimes}_{\iota}\hat{\mathcal{H}}_A \hat{\otimes}_{\varphi}\mathcal{E} \arrow[l,"\kappa^{*}\hat{\otimes}\iota"].
\end{tikzcd}
\]Now we define the inverse of the canonical map $KK_{s,G}(A,B) \rightarrow KK_G(A,B)$. Let $(E,\varphi,F) \in \mathbb{E}_G(A,B)$ and first assume that it is essential. Let 
\[
\bar F \in \mathcal{L}\left(\hat{\mathcal{H}}_A \hat{\otimes}_{\varphi}\mathcal{E}\right)
\]be a $G$-equivariant $F$-connection, which exists by lem.~\ref{lem:inv.conn.}. Put 
\[
\mathrm{Av}(\mathcal{E},\varphi,F)=\left(\mathcal{E},\varphi,\mathrm{Av}(\bar F)\right),
\]where $\mathrm{Av}\left(\bar F\right)$ is regarded as an operator on $\mathcal{E}$ via the identification
\[
\hat{\mathcal{H}}_A^* \hat{\otimes}_{\iota}\hat{\mathcal{H}}_A \hat{\otimes}_{\varphi}\mathcal{E} \cong \mathcal{E},
\]by essentiality.

For a general $(\mathcal{E},\varphi,F) \in \mathbb{E}_G(A,B)$ which is not necessarily essential, choose an $F$-connection 
\[
F_{\mathrm{es}} \in \mathcal{L}\left(\mathcal{E}_{\mathrm{es}}\right)=\mathcal{L}\left(A \hat{\otimes}_{\varphi} \mathcal{E}\right),
\]which exists by lem.~\ref{lem:ess.conn.}. Then put
\[
\mathrm{Av}(\mathcal{E},\varphi,F)=\mathrm{Av}\left(\mathcal{E}_{\mathrm{es}},\varphi_{\mathrm{es}},F_{\mathrm{es}}\right).
\]Now note that, together with prop.~\ref{prop:triviality},
\[
\mathcal{E}_{\mathrm{es}}=A \hat{\otimes}_{\varphi} \mathcal{E}\rightarrow \hat{\mathcal{H}}_A \hat{\otimes}_{\varphi} \mathcal{E} \cong \mathcal{E} \hat{\otimes} \hat{\mathcal{H}} \rightarrow \hat{\mathcal{H}}_B,
\]yields a $G$-invariant isometry
\[
\mathcal{E}_{\mathrm{es}} \rightarrow \hat{\mathcal{H}}_B,
\]and therefore, as an easy check reveals,
\[
\mathrm{Av}(\mathcal{E},\varphi,F) \in \mathbb{E}_{s,G}(A,B).
\]The inverse is then defined by setting
\[
KK_G(A,B) \rightarrow KK_{s,G}(A,B), \quad \left[\left(\mathcal{E},\varphi,F\right)\right] \mapsto \left[\mathrm{Av}\left(\mathcal{E},\varphi,F\right)\right].
\]The proof that this is well-defined and is, in fact, the inverse of the canonical map follows the second half of the proof of \cite[prop.~3.4]{meyer:equivariant-kk}.
\end{proof}

\begin{corollary}\label{cor:relations}
Let $A$ and $B$ be two separable graded $G$-$C^{*}$-algebras. If $A$ is square-integrable then $KK_{s,G}(A,B)$ can be identified with the set of equivalence classes of special $G$-equivariant Kasparov $A$,$B$-bimodules with respect to special operator homotopy and special degenerate elements.
\end{corollary}

\begin{proof}
First note that degenerate special $G$-equivariant Kasparov $A$,$B$-bimodules correspond to degenerate $G$-equivariant Kasparov $A$,$B$-bimodules. Indeed, if $(\mathcal{E},\varphi,F) \in \mathbb{E}_G(A,B)$ is degenerate, then so is $\left(\mathcal{E}_{\mathrm{es}},\varphi_{\mathrm{es}},F_{\mathrm{es}}\right)$, which, in turn, implies that, 
\[
\iota \hat{\otimes}_{\varphi_{\mathrm{es}}}F_{\mathrm{es}} \in  \mathcal{L}\left(\hat{\mathcal{H}}_A \hat{\otimes}_{\varphi_{\mathrm{es}}}\mathcal{E}_{\mathrm{es}}\right),
\]is an $F_{\mathrm{es}}$-connection. Using the fact that 
\[
\kappa=\lim_n\theta_{\chi(u_n)},
\]it follows easily that 
\[
\left(\mathcal{E}_{\mathrm{es}},\varphi_{\mathrm{es}},\mathrm{Av}\left(1 \hat{\otimes}_{\varphi_{\mathrm{es}}}F_{\mathrm{es}}\right)\right)
\]is degenerate. The correspondence of operator homotopies is also easy to observe from the above explicit construction.
\end{proof}

\begin{definition}
Let $A$ and $B$ be two trivially graded $G$-$C^{*}$-algebras. 
\begin{itemize}
\item A $G$-equivariant $A$,$B$-cycle is a pair $(\varphi,P)$ consisting of a $G$-equivariant $*$-homomorphism $\varphi \colon A \rightarrow \mathcal{L}(\mathcal{H}_{B})$ and a $G$-invariant operator $P \in \mathcal{L}(\mathcal{H}_{B})$ such that $[\varphi(a),P]$, $\varphi(a)(P^{2}-P)$ and $\varphi(a)(P-P^{*})$ belong to $\mathcal{K}(\mathcal{H}_{B})$ for each $a \in A$ and $s \in G$.
\item Two $G$-equivariant $A$,$B$-cycles $(\varphi,P)$ and $(\varphi',P')$ are unitarily equivalent if there is a $G$-invariant unitary $U \in \mathcal{L}(\mathcal{H}_{B})$ such that $U\varphi(a)=\varphi'(a)U$ for each $a \in A$ and $UP=P'U$. The set of unitary equivalence classes of $G$-equivariant $A$,$B$-cycles is denoted by $\mathbb{EK}_{G}(A,B)$.
\item An element $(\varphi,P) \in \mathbb{EK}_{G}(A,B)$ is degenerate if $[\varphi(a),P]$, $\varphi(a)(P^{2}-P)$ and $\varphi(a)(P-P^{*})$ are $0$ for each $a \in A$ and $s \in G$. The set of all degenerate elements in $\mathbb{EK}_{G}(A,B)$ is denoted by $\mathbb{DK}_{G}(A,B)$.
\item Two $G$-equivariant $A$,$B$-cycles $(\varphi,P)$ and $(\varphi',P')$ are homological if $\varphi(a)P-\varphi'(a)P'$ belong to $\mathcal{K}(\mathcal{H}_{B})$ for each $a \in A$.
\end{itemize}
\end{definition}

Given $(\varphi,P)$ and $(\varphi',P')$ in $\mathbb{EK}_{G}(A,B)$, their sum $(\varphi,P) \oplus (\varphi',P')$ is defined to be $(\varphi \oplus \varphi', P \oplus P')$, where $\varphi \oplus \varphi' \colon A \rightarrow \mathcal{L}(\mathcal{H}_{B})$ is given by $a \mapsto v_{1}\varphi(a)v_{1}^{*}+v_{2}\varphi'(a) v_{2}^{*}$, and $P \oplus P'$ is set to be $v_{1}Pv_{1}^{*}+v_{2}P'v_{2}^{*}$. Define an equivalence relation $\sim$ on $\mathbb{EK}_{G}(A,B)$ as follows: $(\varphi_{1},P_{1}) \sim (\varphi_{2},P_{2})$ if there are $(\varphi_{1}',P_{1}')$ and $(\varphi_{2}',P_{2}')$ in $\mathbb{DK}_{G}(A,B)$ such that $(\varphi_{1},P) \oplus (\varphi_{1}',P_{1}')$ is homological to $(\varphi_{2},P_{2}) \oplus (\varphi_{2}',P_{2}')$. 

\begin{definition}
Let $A$ and $B$ be two trivially graded $G$-$C^{*}$-algebras. The set $EK_{G}(A,B)$ is defined to be the set of equivalence classes of elements in $\mathbb{EK}_{G}(A,B)$ under the equivalence relation $\sim$.
\end{definition}

Note that for compact $G$, Kasparov writes $E^{1}(A,B)$ in \cite[$\S$7, def.~3, p.~560]{kasparov:operator-k} instead of $EK_{G}(A,B)$. 

\begin{proposition}\label{prop:kk-ek}
Let $A$ and $B$ be two separable trivially graded $G$-$C^{*}$-algebras. If $A$ is square-integrable then
\[
KK_{G}^{1}(A,B) \cong EK_{G}(A,B).
\]
\end{proposition}

\begin{proof}
By th.~\ref{thm:Meyer} and cor.~\ref{cor:relations}, $KK^{1}_{G}(A,B)$ can be identified with the set of equivalence classes of $G$-equivariant Kasparov $A$,$B$-bimodules of the form
\[
\left(\hat{\mathcal{H}}_{B_{(1)}},\varphi,F\right),
\]where $F$ is $G$-invariant and the equivalence relation is taken to be generated by operator homotopy and addition of degenerate elements. By lem.~\ref{lem:clifford} (and the comments thereafter), there are a unique $G$-equivariant $*$-homomorphism $\varphi' \colon A \rightarrow \mathcal{L}(\mathcal{H}_{B})$ and a unique $F' \in \mathcal{L}(\mathcal{H}_{B})$ such that
\[
\varphi=\left(\varphi',\varphi'\right), \quad \text{and} \quad F=\left(F',-F'\right).
\]Define
\[
\mathbb{E}_{G}\left(A,B_{(1)}\right) \rightarrow \mathbb{EK}_{G}(A,B), \quad \left(\hat{\mathcal{H}}_{B_{(1)}},\varphi,F\right) \mapsto \left(\varphi',\frac{F'+1}{2}\right),
\]along with its inverse
\[
\mathbb{EK}_{G}(A,B) \rightarrow \mathbb{E}_{G}\left(A,B_{(1)}\right), \quad (\varphi,P) \mapsto \left(\hat{\mathcal{H}}_{B_{(1)}},(\varphi,\varphi),(2P-1,1-2P)\right).
\]The former map descends to an isomorphism 
\[
KK_{G}^{1}(A,B) \rightarrow EK_{G}(A,B)
\]by lem.~\ref{lem:invarinat-unitary} and the second half of the proof of \cite[$\S$7, lem.~2, p.~561]{kasparov:operator-k}.
\end{proof}

\begin{corollary}
Let $A$ and $B$ be two separable trivially graded $G$-$C^{*}$-algebras. Then 
\[
KK^{1}_{G}(A,B) \cong EK_{G}(A \otimes \mathcal{K}(\mathcal{H}),B).
\]More generally, if $A'$ is a square-integrable separable trivially graded $G$-$C^{*}$-algebra $KK_{G}$-equivalent to $A$ then
\[
KK_{G}^1(A,B) \cong EK_{G}(A',B).
\]
\end{corollary}

\begin{proof}
Note that $A \otimes \mathcal{K}(\mathcal{H})$ is square-integrable since, by prop.~\ref{prop:triviality},
\[
A \otimes \mathcal{K}(\mathcal{H}) \cong \mathcal{H}_{A} \otimes_{\iota^{*}} \mathcal{H}_{A}^{*} \cong \mathcal{H} \otimes \mathcal{H}_{A}^{*} \rightarrow \mathcal{H}_{\mathcal{K}(\mathcal{H}_{A})}
\]yields a $G$-invariant isometry. Then the result follows from prop.~\ref{prop:kk-ek} and the fact that (\cite[th.~2.18]{kasparov:equivariant-kk}) that $\mathcal{K}(\mathcal{H})$ is $KK_{G}$-equivalent to $\mathbb{C}$. However, an independent proof can be given which is interesting in its own right. We sketch this proof now. Firstly, it is slightly convenient, for the purpose of this proof, to consider $EK_{G}(A,B)$ as the set of equivalence classes of elements of $\mathbb{EK}_{G}(A,B)$ with respect to homotopy. Once the result has been established, it will be easy to see that the equivalence relation generated by operator homotopy and addition of degenerate elements in $KK_{G}(A,B)$ corresponds to the equivalence relation generated by homology and addition of degenerate elements. That being said, let 
\[
(\mathcal{E},\varphi,F) \in \mathbb{E}_{G}\left(A,B_{(1)}\right).
\]By lem.~\ref{lem:inv.conn.}, 
\[
\left(\hat{\mathcal{H}}_{A}\hat{\otimes}_{\varphi}\mathcal{E},\iota\hat{\otimes}_{\varphi}\iota,F\hat{\otimes}\iota\right) \in \mathbb{E}_{G}\left(\mathcal{K}(\hat{\mathcal{H}}_{A}),B_{(1)}\right).
\]By prop.~\ref{prop:triviality}, there is a $G$-invariant isometry
\[
\hat{\mathcal{H}}_{A}\hat{\otimes}_{\varphi}\mathcal{E} \cong \mathcal{E} \hat{\otimes} \hat{\mathcal{H}} \rightarrow \hat{\mathcal{H}}_{B_{(1)}}.
\]Therefore, by lem.~\ref{lem:clifford} (and the comments thereafter), there are a unique $G$-equivariant $*$-homomorphism 
\[
\varphi' \colon A \otimes \mathcal{K}(\mathcal{H}) \rightarrow \mathcal{L}(\mathcal{H}_{B}) \left(\text{disregarding the grading on } \hat{\mathcal{H}}_A\right)
\]and a unique $F' \in \mathcal{L}(\mathcal{H}_{B})$ such that
\[
\iota\hat{\otimes}_{\varphi}\iota=\left(\varphi',\varphi'\right), \quad \text{and} \quad F\hat{\otimes} \iota=\left(F',-F'\right).
\]Define
\[
\mathbb{E}_{G}\left(A,B_{(1)}\right) \rightarrow \mathbb{EK}_{G}\left(A \otimes \mathcal{K}(\mathcal{H}),B\right), \quad (\mathcal{E},\varphi,F) \mapsto \left(\varphi',\frac{F'+1}{2}\right).
\]For the inverse, let $(\varphi,P) \in \mathbb{EK}_{G}(A \otimes \mathcal{K}(\mathcal{H}),B)$. Choose a $P$-connection
\[
P' \in \mathcal{L}\left(\hat{\mathcal{H}}_{A}^{*} \otimes_{\varphi} \mathcal{H}_{B}\right).
\]Then the triple
\[
\left(\hat{\mathcal{H}}_{A}^{*} \otimes_{\varphi} \mathcal{H}_{B},\iota^*,P'\right)
\]represents a unique element in 
\[
\mathbb{E}_G\left(A,B_{(1)}\right),
\]via an extension of lem.~\ref{lem:clifford}. Define
\[
\mathbb{EK}_{G}(A,B) \rightarrow \mathbb{E}_{G}(A,B_{(1)}), \quad (\varphi,P) \mapsto \left(\hat{\mathcal{H}}_{A}^{*} \otimes_{\varphi} \mathcal{H}_{B},\iota^*,P'\right),
\]and it follows from \cite[prop.~9, no.~i]{skandalis:some-remarks} that this indeed the inverse to the map defined earlier. The check that these maps descend to
\[
KK_G^1(A,B) \rightarrow EK_{G}(A \otimes \mathcal{K}(\mathcal{H}),B) \text{ and } EK_{G}(A \otimes \mathcal{K}(\mathcal{H}),B) \rightarrow KK_G^1(A,B)
\]to yield the required isomorphism follows the second half of the proof of \cite[$\S$7, lem.~2, p.~561]{kasparov:operator-k}
\end{proof}

Recall (\cite[th.~2.18]{kasparov:equivariant-kk}) that if two separable graded $G$-$C^*$-algebras are $G$-equivarian\-tly Morita equivalent then they are $KK_G$-equivalent. 
 
\begin{proposition}\label{prop:ext-ek}
Let $A$ and $B$ be two separable trivially graded $G$-$C^{*}$-algebras. Then
\[
Ext_{G}(A,B)^{-1} \cong EK_{G}(A,B).
\] 
\end{proposition}

\begin{proof}
Let $\mu \colon A \rightarrow \mathcal{Q}(B \otimes \mathcal{K}(\mathcal{H}))$ be an invertible $G$-equivariant extension. Therefore there are a $G$-equivariant extension $\bar\mu \colon A \rightarrow \mathcal{Q}(B \otimes \mathcal{K}(\mathcal{H}))$, a $G$-equivariant $*$-homomorphism $\varphi \colon A \rightarrow \mathcal{M}(B \otimes \mathcal{K}(\mathcal{H}))$ and a $G$-invariant unitary $u \in \mathcal{M}(B\otimes\mathcal{K}(\mathcal{H}))$ such that for each $a \in A$,
\[
\dot{u}\dot{v}_{1}\mu(a)\dot{v}_{1}^{*}\dot{u}^{*} + \dot{u}\dot{v}_{2}\bar\mu(a)\dot{v}_{2}^{*}\dot{u}^{*} = \dot{\varphi}(a).
\]Since $v_{i}^{*}v_{j}=0$ if $i \neq j$, the following relations hold: for each $a \in A$,
\begin{equation}
\label{eq:dagger}
\tag{$\dagger$}
\dot{\varphi}(a)\dot{u}\dot{v}_{1}=\dot{u}\dot{v}_{1}\mu(a), \quad \dot{v}_{1}\dot{u}^{*}\dot{\varphi}(a)=\mu(a)\dot{v}_{1}^{*}\dot{u}^{*}.
\end{equation}Set $P=uv_{1}v_{1}^{*}u^{*} \in \mathcal{M}(B\otimes\mathcal{K}(\mathcal{H}))$. Then $(\varphi,P) \in \mathbb{EK}_{G}(A,B)$, as can be seen from the final part of the proof of \cite[no.~2, p.~561]{kasparov:operator-k}. Define
\[
Ext_{G}(A,B)^{-1} \rightarrow EK_{G}(A,B), \quad [\mu] \mapsto [(\varphi,P)].
\]To see that this is well-defined, we first claim that the class $[(\varphi,P)]$ is independent of $\bar\mu$, $\varphi$ and $u$. To that end, choose a $G$-equivariant extension $\tilde{\mu} \colon A \rightarrow \mathcal{Q}(B \otimes \mathcal{K}(\mathcal{H}))$, a $G$-equivariant $*$-homomorphism $\varphi' \colon A \rightarrow \mathcal{M}(B \otimes \mathcal{K}(\mathcal{H}))$ and a $G$-invariant unitary $u' \in \mathcal{M}(B\otimes\mathcal{K}(\mathcal{H}))$ such that for each $a \in A$,
\[
\dot{u}'\dot{v}_{1}\mu(a)\dot{v}_{1}^{*}\dot{u}'^{*} + \dot{u}'\dot{v}_{2}\tilde{\mu}(a)\dot{v}_{2}^{*}\dot{u}'^{*} = \dot{\varphi}'(a).
\]We need to show that $[(\varphi,P)]=[(\varphi',P')]$ in $EK_{G}(A,B)$, where $P'=u'v_{1}v_{1}^{*}u'^{*}$. Setting
\[
\varphi'' \colon A \rightarrow \mathcal{M}(B \otimes \mathcal{K}(\mathcal{H})), \quad a \mapsto u'u^{*}\varphi(a)uu'^{*},
\]it follows that $(\varphi,P)$ and $(\varphi'',P')$ are unitarily equivalent via the unitary $u'u^{*}$, i.e., $[(\varphi,P)]=[(\varphi'',P')]$ in $EK_{G}(A,B)$. Using \eqref{eq:dagger}, it follows that 
\[
\dot{\varphi}''(a)\dot{P}'=\dot{u}'\dot{v}_{1}\mu(a)\dot{v}_{1}^{*}\dot{u}'^{*}=\dot{\varphi}'(a)\dot{P}',
\]which means that $(\varphi'',P')$ and $(\varphi',P')$ are homologous in $EK_{G}(A,B)$, which in turn implies that $[(\varphi'',P')]=[(\varphi',P')]$ in $EK_{G}(A,B)$. Thus $[(\varphi,P)]=[(\varphi',P')]$ in $EK_{G}(A,B)$, as we set out to show. Now if $\mu$ were degenerate to begin with then $\varphi$ is given as follows:
\[
\varphi \colon A \rightarrow \mathcal{M}(B \otimes \mathcal{K}(\mathcal{H})), \quad a \mapsto v_{1}\mu(a)v_{1}^{*},
\]so that $(\varphi,P)$ is degenerate in $\mathbb{EK}_{G}(A,B)$. Next assume that $\mu$ is unitarily equivalent, say via $w$, to $\mu'$, i.e., for each $a \in A$,
\[
\mu'(a)=\dot{w}\mu(a)\dot{w}^{*}.
\]Set
\[
w'=uv_{1}wv_{1}^{*}u^{*}+uv_{2}v_{2}^{*}u^{*},
\]and note that the following relations
\[
w'uv_{1}=uv_{1}w, \quad \text{and} \quad w'uv_{2}=uv_{2},
\]imply, for each $a \in A$,
\[
\dot{u}\dot{v}_{1}\mu'(a)\dot{v}_{1}^{*}\dot{u}^{*} + \dot{u}\dot{v}_{2}\bar\mu(a)\dot{v}_{2}^{*}\dot{u}^{*} = \dot{w}'\dot{\varphi}(a)\dot{w}'^{*}.
\]Setting
\[
\varphi' \colon A \rightarrow \mathcal{M}(B\otimes\mathcal{K}(\mathcal{H})), \quad a \mapsto w'\varphi(a)w'^{*},
\]we see that $\mu'$ is being sent, under the correspondence being described, to the element $(\varphi',P) \in \mathbb{EK}_{G}(A,B)$. However, 
\[
P=w'Pw'^{*},
\]i.e., the pair $(\varphi,P)$ and $(\varphi',P)$ are unitarily equivalent in $\mathbb{EK}_{G}(A,B)$, thus concluding the proof that the map 
\[
Ext_{G}(A,B)^{-1} \rightarrow EK_{G}(A,B), \quad [\mu] \mapsto [(\varphi,P)]
\]is well-defined. To see that this map is bijective, we need a few notations. Given $(\varphi,P) \in \mathbb{EK}_{G}(A,B)$, write 
\[
\varphi P \colon A \rightarrow \mathcal{Q}(B\otimes\mathcal{K}(\mathcal{H})), \quad a \mapsto \dot{\varphi}(a)\dot{P},
\]which is a $G$-equivariant extension. When $(\varphi,P)$ is degenerate, then so is $\varphi P$. In order to show injectivity, let $\mu$ and $\mu'$ be two invertible $G$-equivariant extensions such that their associated classes $[(\varphi,P)]$ and $[(\varphi',P')]$ are equal in $EK_{G}(A,B)$. Then there are degenerate elements $(\psi,Q)$ and $(\psi',Q')$ so that up to unitary equivalence, 
\[
(\varphi,P) \oplus (\psi,Q) \text{ and } (\varphi',P') \oplus (\psi',Q')
\]are homologous. Up to unitary equivalence, this means the following: for each $a \in A$, 
\[
\dot{v}_{1}\dot{\varphi}(a)\dot{P}\dot{v}_{1}^{*} + \dot{v_{2}}\dot{\psi}(a)\dot{Q}\dot{v}_{2}^{*} = \dot{v}_{1}\dot{\varphi}'(a)\dot{P}'\dot{v}_{1}^{*} + \dot{v_{2}}\dot{\psi}'(a)\dot{Q}'\dot{v}_{2}^{*},
\]i.e.,
\[
[\varphi P]=[\varphi'P] \in Ext_{G}(A,B).
\]Now we claim that $[\mu]=[\varphi P]$ (resp. $[\mu']=[\varphi'P]$) in $Ext_{G}(A,B)$, which would then yield injectivity. Since $[\mu]+0=[\mu] \in Ext_{G}(A,B)$,
\[
[\mu]=[\dot{v}_{1}\mu\dot{v}_{1}^{*}] \in Ext_{G}(A,B),
\]where
\[
\dot{v}_{1}\mu\dot{v}_{1}^{*} \colon A \rightarrow \mathcal{Q}(B \otimes \mathcal{K}(\mathcal{H})), \quad a \mapsto \dot{v}_{1}\mu(a)\dot{v}_{1}^{*}.
\]Moreover, since, for each $a \in A$,
\[
\begin{aligned}
\dot{u}\dot{v}_{1}\mu(a)\dot{v}_{1}^{*}u^{*} =&{} \dot{u}\dot{v}_{1}\dot{v}_{1}^{*}\dot{u}^{*}\left(\dot{u}\dot{v}_{1}\mu(a)\dot{v}_{1}^{*}\dot{u}^{*} + \dot{u}\dot{v}_{2}\bar\mu(a)\dot{v}_{2}^{*}\dot{u}^{*}\right)\dot{u}\dot{v}_{1}\dot{v}_{1}^{*}\dot{u}^{*}\\
=&{}\dot{u}\dot{v}_{1}\dot{v}_{1}^{*}\dot{u}^{*}\dot{\varphi}(a)\dot{u}\dot{v}_{1}\dot{v}_{1}^{*}\dot{u}^{*},
\end{aligned}
\]it follows that $[\mu]=[\varphi P]$ in $Ext_G(A,B)$; here $u$ and $\bar\mu$ are as in the beginning of the proof. In order to show surjectivity, let $[(\varphi,P)] \in EK_{G}(A,B)$. Put 
\[
u=v_{1}Pv_{1}^{*}+v_{2}(1-P)v_{1}^{*}+v_{1}(1-P)v_{2}^{*}+v_{2}Pv_{2}^{*},
\]and note that $u$ is a self-adjoint unitary such that for each $a \in A$,
\[
\dot{u}\left(\dot{v}_{1}\dot{\varphi}(a)\dot{v}_{1}^{*}+\dot{v}_{2}\dot{\varphi}(a)\dot{v}_{2}^{*}\right)=\left(\dot{v}_{1}\dot{\varphi}(a)\dot{v}_{1}^{*}+\dot{v}_{2}\dot{\varphi}(a)\dot{v}_{2}^{*}\right)\dot{u}.
\]Since, for each $a \in A$,
\[
\dot{v}_{1}\dot{\varphi}(a)\dot{P}\dot{v}_{1}^{*}+\dot{v}_{2}\dot{\varphi}(a)(1-\dot{P})\dot{v}_{2}^{*}=\left(\dot{v}_{1}\dot{\varphi}(a)\dot{v}_{1}^{*}+\dot{v}_{2}\dot{\varphi}(a)\dot{v}_{2}^{*}\right)\left(\dot{v}_{1}\dot{P}\dot{v}_{1}^{*}+\dot{v}_{2}(1-\dot{P})\dot{v}_{2}^{*}\right),
\]and 
\[
\dot{v}_{1}\dot{P}\dot{v}_{1}^{*}+\dot{v}_{2}(1-\dot{P})\dot{v}_{2}^{*}=\dot{u}\dot{v}_{1}\dot{v}_{1}^{*}\dot{u},
\]it follows that
\[
\dot{v}_{1}\dot{\varphi}(a)\dot{P}\dot{v}_{1}^{*}+\dot{v}_{2}\dot{\varphi}(a)(1-\dot{P})\dot{v}_{2}^{*}=\dot{u}\dot{v}_{1}\dot{\varphi}(a)\dot{v}_{1}^{*}\dot{u},
\]i.e., $\varphi P$ is an invertible $G$-equivariant extension, with inverse $\varphi(1-P)$, which is being sent to 
\[
\left[\left(v_{1}\varphi v_{1}^{*},v_{1}Pv_{1}^{*}+v_{2}(1-P)v_{2}^{*}\right)\right]=[(\varphi,P)] \oplus [(0,1-P)] \in EK_G(A,B).
\]Since $[(0,1-P)]$ is $0$ in $EK_G(A,B)$, the proof is now complete.
\end{proof}

\begin{theorem}\label{thm:ext=kk1}
Let $A$ and $B$ be two separable trivially graded $G$-$C^{*}$-algebras. If $A$ is square-integrable then
\[
KK^{1}_{G}(A,B) \cong Ext_{G}(A,B)^{-1}.
\]
\end{theorem}

\begin{proof}
Combine prop.~\ref{prop:kk-ek} and prop.~\ref{prop:ext-ek}.
\end{proof}

In particular, we reestablish the first of the following results which was obtained by Thomsen with a somewhat different approach, c.f. \cite[th~7.1]{thomsen:equivariant-kk-and-extension}. 

\begin{corollary}
Let $A$ and $B$ two separable trivially graded $G$-$C^{*}$-algebras. Then 
\[
KK^{1}_{G}(A,B) \cong Ext_{G}\left(A \otimes \mathcal{K}(\mathcal{H}),B\right)^{-1}.
\]More generally, if $A'$ is a square-integrable separable trivially graded $G$-$C^{*}$-algebra $KK_{G}$-equivalent to $A$ then
\[
KK_{G}^1(A,B) \cong Ext_{G}(A',B)^{-1}.
\]
\end{corollary}

Suppose $X$ is a $G$-space, i.e., it is locally compact and is equipped with a continuous $G$-action. A $G$-$C_{0}(X)$-algebra (\cite[def.~1.5]{kasparov:equivariant-kk}) is a pair $(A,\theta_{A})$ consisting of a $G$-$C^{*}$-algebra $A$ and a nondegenerate $G$-equivariant $*$-homomorphism $\theta_{A} \colon C_{0}(X) \rightarrow \mathcal{M}(A)$ such that $\theta_{A}(C_{0}(X)) \subset \mathcal{Z} \mathcal{M}(A)$, the center of the multiplier algebra $\mathcal{M}(A)$. By slightly abusing notation, we shall only write $A$ for a $G$-$C_{0}(X)$-algebra $(A,\theta_{A})$, suppressing the structural map $\theta_{A}$. We shall also write $fa$ for $\theta_{A}(f)(a)$, where $f \in C_{0}(X)$ and $a \in A$.

Recall that $X$ is said to be a proper $G$-space (\cite[def.~1, p.~III.27]{bourbaki:book-topology-1-4}) if the map $G \times X \rightarrow X \times X$, $(s,x) \mapsto (s(x),x)$ is proper. By \cite[prop.~7, p.~III.31]{bourbaki:book-topology-1-4} and \cite[th.~1, p.~III.33]{bourbaki:book-topology-1-4}, resp., $X$ is a proper $G$-space if any of the following conditions holds:
\begin{itemize}
\item for each pair of points $x,y \in X$, there are neighborhoods $V_x \ni x$ and $V_y \ni y$ such that the set $\{s \in G : s(V_x) \cap V_y \neq \emptyset\}$ is relatively compact in $G$;
\item for each pair of compact subsets $K,L \subset X$, the set $\{s \in G : s(K) \cap L \neq \emptyset\}$ is compact in $G$.
\end{itemize}

By \cite[prop.~3, p.~III.29]{bourbaki:book-topology-1-4} and \cite[prop.~9, p.~III.33]{bourbaki:book-topology-1-4}, the space of orbits $X/G$ is locally compact, whenever $X$ is a proper $G$-space. A $G$-$C^*$-algebra $A$ is said to be a proper $G$-$C^*$-algebra (\cite[def. 5.6]{kasparov-skandalis:bolic-spaces}) if there exists a proper $G$-space $X$ such that $A$ is a $G$-$C_0(X)$-algebra.

\begin{theorem}
Let $A$ and $B$ be two separable trivially graded $G$-$C^{*}$-algebras. If either $A$ or $B$ is proper then 
\[
KK_{G}^{1}(A,B) \cong Ext_{G}(A,B)^{-1}.
\]
\end{theorem}

\begin{proof}
Assume first that $A$ is proper, so that there is a proper $G$-space $X$ such that $A$ is a $G$-$C_0(X)$-algebra. We claim that $A$ is square integrable. To see this, recall that a non-negative function $c \in C_b(X)$ is said to be a cut-off function on $X$ if the following conditions are satisfied:
\begin{itemize}
\item for any compact subset $K \subset X$, the set $\mathrm{supp}(c) \cap GK$ is compact;
\item for any $x \in X$, 
\[
\int_G c(s^{-1}(x))\,ds=1.
\]
\end{itemize}The second condition above may be written in a compact way as 
\[
\int_G s(c)\,ds=1.
\]By \cite[prop.~8, p.~51]{bourbaki:book-integration-7-8}, there exists a cut-off function on the proper $G$-space $X$. Note that \cite[prop.~5.5]{kasparov-skandalis:bolic-spaces}
\[
A \rightarrow L^{2}(G,A), \quad a \mapsto (s \mapsto \sqrt{s(c)}a),
\]is a $G$-invariant isometry, hence prop.~\ref{prop:triviality} yields that $A$ is square-integrable. Then th.~\ref{thm:ext=kk1} gives one-half of the result.

Now assume that $B$ is proper, therefore there is a proper $G$-space, which we write $X$ again, such that $B$ is a $G$-$C_0(X)$-algebra. By virtue of prop. \ref{prop:ext-ek}, we need only show 
\[
KK_{G}^{1}(A,B) \cong EK_{G}(A,B).
\]We first claim that the canonical map
\[
KK_{s,G}(A,B) \rightarrow KK_G(A,B)
\]is bijective. To that end, let $(\mathcal{E},\varphi,F) \in \mathbb{E}_{G}(A,B)$. Note that $\mathcal{K}(\mathcal{E})$ can be made into a $C_0(X)$-algebra such that for $x \in \mathcal{E}$, $b \in B$ and $f \in C_0(X)$,
\[
fxb=xfb.
\]By virtue of the definition, any $T \in \mathcal{L}(\mathcal{E})$ is automatically $C_0(X)$-linear. Once more
\[
\mathcal{E} \rightarrow L^{2}(G,\mathcal{E}), \quad x \mapsto (s \mapsto \sqrt{s(c)}x),
\]is a $G$-invariant isometry in degree zero, hence prop.~\ref{prop:triviality} yields a $G$-invariant isometry
\[
\mathcal{E} \rightarrow \hat{\mathcal{H}}_{B}
\]in degree zero. Put
\[
\mathrm{Av}(F) \in \mathcal{L}(\mathcal{E}), \quad \mathrm{Av}(F)=\int_{G}s(c)s(F)\,ds,
\]where the integral converges in the strict topology, see \cite[p.~165]{kasparov:equivariant-kk}. Because $c$ is a cut-off function on $X$, $\mathrm{Av}(F)$ is $G$-invariant and in fact, is a compact perturbation of $F$. Set
\[
\mathrm{Av}\left(\mathcal{E},\varphi,F\right)=\left(\mathcal{E},\varphi,\mathrm{Av}(F)\right),
\]and an easy check implies that 
\[
\mathrm{Av}\left(\mathcal{E},\varphi,F\right) \in \mathbb{E}_{s,G}(A,B).
\]Once more, the proof that this is well-defined and is, in fact, the inverse of the canonical map follows the second half of the proof of \cite[prop.~3.4]{meyer:equivariant-kk}. Together with this bijection, we need only run the proof of prop.~\ref{prop:kk-ek} once again, to complete the proof.
\end{proof}

In comparing the above result with \cite[th. 9.2]{thomsen:equivariant-kk-and-extension}, note that Thomsen only uses the fact that there is a $G$-invariant isometry 
\[
\mathcal{E} \rightarrow \hat{\mathcal{H}}_B,
\]whereas we, along with the above fact, use the full power of properness in obtaining a $G$-invariant compact perturbation of $F$.

\begingroup
\renewcommand{\emph}[1]{#1}
\renewcommand{\textbf}[1]{#1}

\endgroup

\!

\begingroup
\parindent=0pt
\footnotesize

Suvrajit Bhattacharjee

\smallskip

Wydział Matematyki (Sekretariat 2009),

Uniwersytet w Białymstoku,

ul. Ciołkowskiego 1M,

15-245 Białystok,

Poland.

suvra.bh@gmail.com

\!

Marzieh Forough

\smallskip

Department of Applied Mathematics, Faculty of Information Technology,

Czech Technical University in Prague,

Th\'akurova 9,

160 00 Prague 6,

Czech Republic.

foroumar@fit.cvut.cz
\endgroup
\end{document}